\documentclass[11pt,twoside]{article}
\makeatletter
\def\ps@journal{%
 \def\@evenhead{\small\thepage\hfil\textsc{Zhongmin Shen}\hfil\phantom{\thepage}}%
 \def\@oddhead{\small\phantom{\thepage}\hfil\textsc{Ricci and Riemann curvature in Finsler geometry}\hfil\thepage}%
 \let\@evenfoot\@empty\let\@oddfoot\@empty}
\renewcommand\section{\@startsection{section}{1}{\z@}%
 {-3.1ex plus -.7ex minus -.2ex}{1.5ex plus .2ex}%
 {\normalfont\large\bfseries\centering}}
\renewcommand\subsection{\@startsection{subsection}{2}{\z@}%
 {-2.6ex plus -.5ex minus -.2ex}{1ex plus .1ex}%
 {\normalfont\normalsize\bfseries}}
\renewcommand{\@seccntformat}[1]{\csname the#1\endcsname.\enspace}
\@addtoreset{equation}{section}

\def\@begintheorem#1#2{\trivlist\item[\hskip\labelsep
 \normalfont\bfseries #1 #2.]\itshape}
\def\@opargbegintheorem#1#2#3{\trivlist\item[\hskip\labelsep
 \normalfont\bfseries #1 #2 \normalfont(#3).]\itshape}
\makeatother
\newcommand{\Ric}{{\rm Ric}}
\newcommand{\tr}{{\rm tr}}
\newcommand{\Div}{{\rm div}}

\newcommand{\R}{{\bf R}}
\newcommand{\proofstart}{\par\noindent\textit{Proof.}\enspace}
\newcommand{\proofmain}[1]{\par\noindent\textit{Proof of Theorem~\ref{#1}.}\enspace}
\newcommand{\proofsquare}{\hbox{\vbox{\hrule\hbox{\vrule\kern.65em
 \vbox to .65em{}\vrule}\hrule}}}
\newcommand{\qedend}{\ifvmode\nobreak\vskip-.7\baselineskip\noindent\fi
 \unskip\nobreak\hfill\penalty50\hskip1em\hbox{}\nobreak\hfill
 \proofsquare\par\smallskip}
\newtheorem{main}{Theorem}

\newtheorem{lemma}{Lemma}[section]
\newtheorem{prop}[lemma]{Proposition}

\newtheorem{cor}[lemma]{Corollary}
\title{Ricci Curvature and Riemann Curvature in Finsler Geometry}
\author{Zhongmin Shen}
\date{}
\begin{document}
\thispagestyle{plain}
\begin{center}
{\LARGE\bfseries Ricci Curvature and Riemann Curvature\\[3pt]
in Finsler Geometry\par}
\vspace{12pt}
{\large\scshape Zhongmin Shen\par}
\vspace{3pt}
{\small Indiana University Indianapolis\\
zshen@iu.edu\par}
\end{center}
\medskip
\begin{quotation}
\small
\noindent\textsc{Abstract.}
Let $\Ric_{ij}$ denote the symmetric contraction of the curvature
of the Berwald connection. On a connected Finsler manifold of
dimension $n\geq3$, we prove that
$\Ric_{ij}=(n-1)\lambda(x)g_{ij}$ implies that $\lambda$ is constant.
In dimension three this equation characterizes metrics of constant
flag curvature. More generally, in dimension three the tangent norm
and the values of $\Ric_{ij}$ in all directions at a point determine
the Riemann curvature there. The proof uses an integral identity on
the indicatrix and a reconstruction of the $\chi$-curvature from the
$H$-curvature. We apply the reconstruction formulas to spherically
symmetric Einstein metrics and give an example showing why data on
an open cone of directions may be insufficient.

\medskip
\noindent\textit{2020 Mathematics Subject Classification.} 53B40, 53C60.

\smallskip
\noindent\textit{Keywords.} Finsler metric, Ricci tensor, flag curvature,
$\chi$-curvature, Ricci--Schur lemma.
\end{quotation}

\section{Introduction}
On a three-dimensional Riemannian manifold the metric and the
Ricci tensor determine the full curvature tensor. In particular,
a connected Einstein three-manifold has constant sectional curvature.
We ask which Ricci tensor gives the corresponding results in
Finsler geometry.

Let $F$ be a Finsler metric on $M$. For $0\ne y\in T_xM$,
let $R_y=(R^i{}_k)$ denote the Riemann curvature, viewed as an
endomorphism of $T_xM$. Its trace $\Ric=R^m{}_m$ is the Ricci
curvature. Since $\Ric$ need not be quadratic in $y$, the choice of
a Ricci tensor requires some care. One natural choice is the
vertical Hessian $\widetilde{\Ric}_{ij}=\Ric_{\cdot i\cdot j}/2$,
where a dot denotes differentiation with respect to $y$.
Li and Shen \cite[Section 4]{LS} considered the symmetric contraction of
the curvature of the Berwald connection,
\begin{equation}\label{LS}
 \Ric_{ij}:={1\over2}(R^m{}_{imj}+R^m{}_{jmi})
 ={1\over2}\Ric_{\cdot i\cdot j}+H_{ij}.
\end{equation}
Both tensors contract with $y^iy^j$ to give $\Ric$. They agree
for a Riemannian metric. We show how the additional term $H_{ij}$
in (\ref{LS}) enters the reconstruction of $R_y$.

Let $E_{ij}$ denote the mean Berwald curvature and
$H_{ij}=E_{ij|m}y^m$ its derivative along geodesics. Here $E_{ij}=S_{\cdot i\cdot j}/2$. We use the
Berwald connection and the normalization of \cite{LS,Shen}. Thus
\begin{equation}\label{chi}
 \chi_i=-{1\over6}(2R^m{}_{i\cdot m}+\Ric_{\cdot i}),\qquad
 H_{ij}={1\over2}(\chi_{i\cdot j}+\chi_{j\cdot i}).
\end{equation}
In terms of the $S$-curvature of any smooth positive volume density,
\[
 2\chi_i=S_{\cdot i|m}y^m-S_{|i}=\Xi_i .
\]
The expression on the right already occurs in the preprint of
Chen, Mo and Shen \cite[Eq. (21) of the preprint]{CMS}, where
the curvature identity is attributed to Mo \cite{Mo}. It was
studied as a separate quantity $\Xi$ in \cite[(1.1), Lemmas 2.1
and 2.2]{Early}. In that notation
$H_{ij}=(\Xi_{i\cdot j}+\Xi_{j\cdot i})/4$.
For the spray formulation see \cite{Iso,Shen}.

For a spray, $H=0$ if and only if $\chi_i=f_{ij}(x)y^j$ with
$f_{ij}=-f_{ji}$ \cite[Theorem 1.2]{LS}. For a Finsler metric we show that the skew form
$f_{ij}$ must vanish.
For a class of warped product metrics the equivalence of
$H=0$ and $\chi=0$ was studied by Sun, Zhang and Wu \cite{SZW}.
Our first result is pointwise in the base variable.

\begin{main}\label{A}
Let $F$ be a Finsler metric in dimension $n\geq2$. At each $x$ the
norm $F(x,\cdot)$ and $H_{ij}(x,\cdot)$ determine $\chi_i(x,\cdot)$.
In particular,
\[
 H(x,\cdot)=0\quad\Longleftrightarrow\quad \chi(x,\cdot)=0.
\]
\end{main}

The symmetric part of the vertical derivative of $\chi$ determines its skew part
up to a constant skew form on the tangent space. Integration over
the unit ball fixes this constant. The argument uses the symmetry of
$g_y(R_yu,v)$ in $u,v$.

The Ricci--Schur problem illustrates the difference between the
two tensors. For $n\geq3$, does the Einstein equation
\[
 \Ric=(n-1)\lambda(x)F^2
\]
force $\lambda$ to be constant? Villase\~nor \cite{V} proved
constancy for weakly Landsberg metrics. In general, Heefer, Villase\~nor and Fuster
\cite[Theorem 1.1]{HVF} answered this question in the negative.
In dimension three they constructed reversible real-analytic
spherically symmetric metrics on a ball about the origin with
\[
 d_F(0,x)=|x|,\qquad \Ric=\Lambda(|x|^2)F^2,
\]
where $\Lambda$ is any real-analytic function near zero.
Their metrics are strongly convex in every nonzero direction.
The tensor denoted by $R_{ij}$ in \cite[(7)]{HVF} is
$\widetilde{\Ric}_{ij}$ here. Thus, with $2\lambda(x)=\Lambda(|x|^2)$,
\[
 \widetilde{\Ric}_{ij}=2\lambda(x)g_{ij},\qquad
 \Ric_{ij}=2\lambda(x)g_{ij}+H_{ij}.
\]
The equation $\Ric_{ij}=2\lambda(x)g_{ij}$ therefore imposes the
additional condition $H=0$. To explain its geometric significance,
we recall the Riemannian argument in dimension three.

For a Riemannian metric $g$,
write $S_{ij}$ for its Ricci tensor and $s=g^{ij}S_{ij}/3$ for
its mean eigenvalue. With indices ordered so that
$g_{ia}R^a{}_k=R_{ijkl}y^jy^l$, we have
\begin{eqnarray*}
 R_{ijkl}&=&g_{ik}S_{jl}+g_{jl}S_{ik}-g_{il}S_{jk}-g_{jk}S_{il}\\
 &&{}-{3s\over2}(g_{ik}g_{jl}-g_{il}g_{jk}).
\end{eqnarray*}
Indeed, the right side has the curvature symmetries and its
contraction in $i,k$ gives $S_{jl}$. In an orthonormal frame
the three diagonal Ricci entries are the pairwise sums of the
three sectional curvatures of the coordinate planes. The three
off-diagonal entries give the remaining entries of the symmetric
curvature operator on two-forms, up to signs. Thus the contraction
determines the whole tensor.

In particular, at each point,
\[
 S_{ij}=2\lambda g_{ij}\quad\Longleftrightarrow\quad
 R_{ijkl}=\lambda(g_{ik}g_{jl}-g_{il}g_{jk}).
\]
Thus the Ricci tensor is isotropic if and only if the Riemann
curvature is isotropic. Schur's lemma then gives constancy of
$\lambda$ on a connected manifold.

For a Finsler metric we call the Ricci tensor isotropic when
the factor of proportionality depends only on $x$. The same
equivalence holds for the tensor in (\ref{LS}).

\begin{main}\label{B}
Let $F$ be a Finsler metric on a connected three-manifold. Put
$s=g^{ij}\Ric_{ij}/3$. The following conditions are equivalent.
\begin{enumerate}
\item[(i)] $\Ric_{ij}=s g_{ij}$.
\item[(ii)] $\Ric_{ij}=2\lambda(x)g_{ij}$ for some function $\lambda$ on $M$.
\item[(iii)] $F$ has constant flag curvature $\lambda$.
\end{enumerate}
In this case $s=2\lambda$. In particular, $\Ric_{ij}=0$ if and
only if $R_y=0$ for all $y\ne0$.
\end{main}

We first show that the mean $s$ in (i) is independent of direction.
At a fixed $x$, (ii) together with
Corollary~\ref{einstein} gives $\Ric=2\lambda F^2$ and $\chi=0$.
An integral identity on the indicatrix then gives
$R^i{}_k=\lambda(F^2\delta^i_k-y^iy_k)$.
Finally, a contracted Bianchi identity gives $d\lambda=0$.
The integral argument in Section~\ref{rigidity} is related to
Blaschke's proof of infinitesimal rigidity for convex surfaces
\cite{Iz}.

The constancy of the coefficient has a separate proof in all
dimensions $n\geq3$.

\begin{main}\label{SchurAll}
Let $F$ be a Finsler metric on a connected manifold of dimension
$n\geq3$. If $\Ric_{ij}=(n-1)\lambda(x)g_{ij}$, then $\lambda$
is constant.
\end{main}

By Theorem~\ref{A} the hypothesis amounts to the scalar Einstein
equation together with $\chi=0$. We integrate the contracted
Bianchi identity over a shell in each tangent space. The key
observation is that the trace of the Berwald connection coefficients
is a vertical gradient. This argument is independent of the
vanishing lemma in dimension three.

In Section~\ref{comparison}, Proposition~\ref{direct} gives an
equation on the indicatrix that determines the trace-free part
of $R_y$ from the trace-free Ricci tensor. Section~\ref{formulas}
gives two reconstruction formulas. When $\Ric=2c(x)F^2$, the
correction to isotropic curvature is determined by $\chi$.
When $\chi=0$, it is determined by the variation of $\Ric$ on
the indicatrix. In both cases the norm at $x$ is fixed.

Section~\ref{examples} illustrates these results. In particular,
for the metrics of \cite{HVF} with nonconstant $\Lambda$,
Proposition~\ref{radial} shows that $H$ vanishes at the center
but is nonzero in some direction at every sufficiently close
point other than the center. Proposition~\ref{cone} explains why data
near one direction do not suffice to determine $R_y$ there.

All metrics are smooth and strongly convex in every nonzero
direction. None of the main theorems requires completeness or reversibility.

\section{Curvature identities}
\subsection{The Jacobi endomorphism and its trace}
Let $\dim M=n\geq 2$. Let $g_{ij}=(F^2)_{\cdot i\cdot j}/2$,
$y_i=g_{ij}y^j$. We use the standard angular tensors
\[
 h_{ij}=g_{ij}-F_{\cdot i}F_{\cdot j},\qquad
 h^i{}_k=g^{ij}h_{jk}=\delta^i_k-F^{-2}y^iy_k.
\]
In particular, $h^i{}_ky^k=0$, $h^i{}_i=n-1$, and $h^i{}_mh^m{}_k=h^i{}_k$.
Thus $h_y$ is the $g_y$-orthogonal projection onto $y^\perp$.
We use the convention that a Jacobi field satisfies
$D_{\dot c}D_{\dot c}J+R_{\dot c}J=0$. Recall that $R_y$ is
self-adjoint with respect to $g_y$, is homogeneous of degree two and
satisfies $R_y(y)=0$ \cite{BCS}.

Here are the basic conventions used below. A Finsler metric is a
positive, smooth function on the nonzero tangent vectors satisfying
\[
 F(x,ty)=tF(x,y)\quad(t>0),\qquad
 g_{ij}(x,y)v^iv^j>0\quad(v\ne0).
\]
Repeated indices are summed. Euler's identity for a function $f$
of degree $d$ is $y^if_{\cdot i}=df$. Applied to $F^2/2$ it gives
\[
 (F^2/2)_{\cdot i}=g_{ij}y^j=y_i,\qquad
 g_{ij}y^iy^j=F^2,\qquad F_{\cdot i}=y_i/F.
\]
The flag curvature of the plane spanned by $y$ and an independent
vector $v$ is
\[
 {\cal K}(y,v)=
 {g_y(R_yv,v)\over F^2g_y(v,v)-g_y(y,v)^2}.
\]
Scalar flag curvature means that this quotient is independent of
$v$ for each fixed $(x,y)$; constant flag curvature means that
it is also independent of $(x,y)$. For an orthonormal basis
$e_1,\ldots,e_{n-1}$ of the perpendicular space,
\[
 \Ric=\sum_{a=1}^{n-1}g_y(R_ye_a,e_a)
      =F^2\sum_{a=1}^{n-1}{\cal K}(y,e_a).
\]
Thus the function $K$ introduced below is the average flag
curvature, whether or not the metric has scalar flag curvature.

For reference, the spray coefficients and the horizontal derivative
are given in local coordinates by
\[
 G^i={1\over4}g^{il}
 ((F^2)_{x^k\cdot l}y^k-(F^2)_{x^l}),\qquad
 N^i_j=G^i_{\cdot j},\qquad
 \delta_j=\partial_{x^j}-N^a_j\partial_{y^a}.
\]
The Berwald connection coefficients are
$\Gamma^i_{jk}=G^i_{\cdot j\cdot k}$. For example,
\[
 A^i{}_{k|j}=\delta_j A^i{}_k+
 \Gamma^i_{aj}A^a{}_k-\Gamma^a_{kj}A^i{}_a.
\]
In these conventions
\[
 R^i{}_k=2G^i_{x^k}-y^jG^i_{x^j\cdot k}
       +2G^jG^i_{\cdot j\cdot k}-G^i_{\cdot j}G^j_{\cdot k}.
\]
The mean Berwald curvature is $E_{ij}=G^m_{\cdot m\cdot i\cdot j}/2$.
For a volume density $\sigma(x)$, the $S$-curvature is
$S=G^m_{\cdot m}-y^m(\log\sigma)_{x^m}$, so that
$E_{ij}=S_{\cdot i\cdot j}/2$ is independent of $\sigma$.
The curvature $H$ is the derivative of $E$ along geodesics,
as defined in the introduction.

\subsection{Curvature conventions and contractions}
We record the identities needed for the two Schur arguments.
Write $L=F^2/2$. From the spray formula and Euler's identity,
\[
 2g_{ia}G^a=y^bL_{x^b\cdot i}-L_{x^i},\qquad
 2y_aG^a=y^bL_{x^b}.
\]
Differentiate the second equality in $y^j$ and use the first:
\[
 2g_{ja}G^a+2y_aN^a_j=L_{x^j}+y^b L_{x^b\cdot j},
 \qquad y_a N^a_j=L_{x^j}.
\]
Thus $\delta_j L=0$. In particular,
\begin{equation}\label{parallel}
 y^i{}_{|j}=-N^i_j+\Gamma^i_{aj}y^a=0,\qquad
 y_{i|j}=\delta_j y_i-\Gamma^a_{ij}y_a=(\delta_j L)_{\cdot i}=0.
\end{equation}
These identities do not require $g_{ik|j}=0$.

Put $Q^i{}_{kl}=\delta_kN^i_l-\delta_lN^i_k$. Since
$N^i_l y^l=2G^i$ and $\Gamma^i_{al}y^l=N^i_a$, we have
\begin{eqnarray*}
 Q^i{}_{kl}y^l
 &=&2G^i_{x^k}-N^a_k N^i_a-y^lG^i_{x^l\cdot k}
                   +2G^a\Gamma^i_{ak}=R^i{}_k,\\
 Q^i{}_{kl\cdot j}
 &=&\delta_k\Gamma^i_{lj}-\delta_l\Gamma^i_{kj}
    +\Gamma^i_{ak}\Gamma^a_{lj}-\Gamma^i_{al}\Gamma^a_{kj}
    =R^i{}_{jkl}.
\end{eqnarray*}
The second line fixes the index order for the Berwald curvature
in (\ref{LS}). Its cyclic sum over $j,k,l$ is zero by symmetry
of the two lower indices of $\Gamma$. Therefore
\begin{eqnarray*}
 R^i{}_{k\cdot l}-R^i{}_{l\cdot k}
 &=&2Q^i{}_{kl}+
 (Q^i{}_{ka\cdot l}-Q^i{}_{la\cdot k})y^a\\
 &=&2Q^i{}_{kl}+Q^i{}_{kl\cdot a}y^a=3Q^i{}_{kl}.
\end{eqnarray*}
Here $Q$ has degree one. Contracting and using (\ref{chi}) gives
\begin{equation}\label{Qtrace}
 Q^m{}_{km}={1\over3}(R^m{}_{k\cdot m}-\Ric_{\cdot k})
           =-\chi_k-{1\over2}\Ric_{\cdot k}.
\end{equation}
For example, the sign of $H$ in (\ref{LS}) can now be checked
directly. By skew symmetry in the last two indices,
\[
 R^m{}_{imj}=(Q^m{}_{mj})_{\cdot i}
 =\chi_{j\cdot i}+{1\over2}\Ric_{\cdot j\cdot i}.
\]
Symmetrizing in $i,j$ gives (\ref{LS}).

Finally, the commutators of the adapted frame are
\[
 [\delta_k,\delta_l]=-Q^i{}_{kl}\partial_{y^i},\qquad
 [\delta_j,\partial_{y^a}]=\Gamma^i_{ja}\partial_{y^i}.
\]
The Jacobi identity yields
\[
 \sum_{\rm cyc(j,k,l)}
   (\delta_j Q^i{}_{kl}+\Gamma^i_{aj}Q^a{}_{kl})=0.
\]
In this cyclic sum the terms $-\Gamma^a_{kj}Q^i{}_{al}$
and $-\Gamma^a_{lj}Q^i{}_{ka}$ from the lower indices cancel
in pairs. We obtain the horizontal Bianchi identity
\begin{equation}\label{bianchi}
 Q^i{}_{kl|j}+Q^i{}_{lj|k}+Q^i{}_{jk|l}=0.
\end{equation}

\subsection{The trace-free part of the Riemann curvature}
We first separate the trace of $R_y$ from its trace-free part.
Since $R_y$ annihilates $y$, its trace on the angular space is
$\Ric$.  Set $K=\Ric/((n-1)F^2)$ and put
\begin{equation}\label{split}
 T^i{}_k=R^i{}_k-{\Ric\over n-1}h^i{}_k=R^i{}_k-K(F^2\delta^i_k-y^iy_k).
\end{equation}
Then $T_y$ is self-adjoint, $T_y(y)=0$ and $\tr T_y=0$.
Since $K_{\cdot m}y^m=0$ and $y_{k\cdot m}=g_{km}$, we have
\begin{eqnarray*}
 (KF^2\delta^m_k)_{\cdot m}&=&F^2K_{\cdot k}+2Ky_k,\\
 (Ky^my_k)_{\cdot m}&=&K_{\cdot m}y^my_k+nKy_k+Ky^mg_{km}\\
 &=&(n+1)Ky_k,\\
 \left(K(F^2\delta^m_k-y^my_k)\right)_{\cdot m}
 &=&F^2K_{\cdot k}-(n-1)Ky_k.
\end{eqnarray*}
Substituting this identity and
$\Ric_{\cdot k}=(n-1)(F^2K_{\cdot k}+2Ky_k)$ in (\ref{chi}) gives, more explicitly,
\begin{eqnarray*}
 -6\chi_k&=&2T^m{}_{k\cdot m}+2F^2K_{\cdot k}-2(n-1)Ky_k\\
 &&{}+(n-1)(F^2K_{\cdot k}+2Ky_k)\\
 &=&2T^m{}_{k\cdot m}+(n+1)F^2K_{\cdot k}.
\end{eqnarray*}
Thus
\begin{equation}\label{div}
 T^m{}_{k\cdot m}=-3\chi_k-{n+1\over2}F^2K_{\cdot k}.
\end{equation}
Differentiating $T^m{}_ky^k=0$ with respect to $y^m$ and summing gives
\[
 T^m{}_{k\cdot m}y^k=-T^m{}_m=0.
\]
Thus the divergence is an angular covector. In dimension three,
\[
 T^m{}_{k\cdot m}=-3\chi_k-2F^2K_{\cdot k}.
\]
If $K$ depends only on $x$, this divergence vanishes precisely
when $\chi=0$.

\section{Recovery of the $\chi$-curvature}\label{recoverchi}
The first problem is to recover the skew part of the vertical derivative
of $\chi$, that is,  $\chi_{i\cdot j}-\chi_{j\cdot i}$. The symmetric vertical derivative cannot distinguish $\chi_i$ from
$\chi_i+c_{ij}y^j$, where $c_{ij}$ is a constant skew matrix. We will
use integration to remove this ambiguity. This is where the fact that
the spray is induced by a Finsler metric is used.

Fix $x$ and write $V=T_xM$, $B=\{F<1\}\subset V$ and
$\Sigma=\partial B$. Write $\iota:\Sigma\to V$ for the inclusion.
Let $\Omega$ be a constant volume form on $V$
and let $Y=y^i\partial/\partial y^i$ be the radial vector field.
The area form used throughout this section is
\[
 \mu=\iota^*(\iota_Y\Omega),\qquad
 \mu_w(u_1,\ldots,u_{n-1})=\Omega(w,u_1,\ldots,u_{n-1}).
\]
Here $\iota_Y$ means insertion of $Y$ into the first slot of a
differential form. The pullback of $\Omega$ itself to $\Sigma$
would be zero, since $\dim\Sigma=n-1$. We orient $\Sigma$ so
that $\mu$ is positive. Put $p_i=(F^2)_{\cdot i}/2$.
For the map $(r,w)\mapsto rw$, differentiation gives
\[
 dy=w\,dr+r\,dw,\qquad
 \Omega=r^{n-1}dr\wedge\mu.
\]
In particular, $\int_B\Omega=\int_\Sigma\mu/n$.
On $\Sigma$ one has $p_i\,dy^i=dF$ in the ambient space. In
particular, for a vector field $X$ its flux form on $\Sigma$ is
$p_i X^i\mu$, since $p_i y^i=1$.

\begin{lemma}\label{average}
For any Finsler metric in dimension $n\geq2$,
\begin{equation}\label{mean}
 \int_B(\chi_{i\cdot j}-\chi_{j\cdot i})\,\Omega=0.
\end{equation}
\end{lemma}
\proofstart
For fixed $i,j$ consider the vector field on $V\setminus\{0\}$
\[
 X^m=2(p_iR^m{}_j-p_jR^m{}_i)
       +\Ric(p_i\delta^m_j-p_j\delta^m_i).
\]
Since $p_mR^m{}_j=0$, we have $p_m X^m=0$. Thus $X$ is
tangent to each level set of $F$.
As $p_{i\cdot m}=g_{im}$ and $g_{im}R^m{}_j=g_{jm}R^m{}_i$,
the product rule gives
\begin{eqnarray*}
 X^m{}_{\cdot m}
 &=&2(g_{im}R^m{}_j-g_{jm}R^m{}_i)
       +\Ric(g_{ij}-g_{ji})\\
 &&+2(p_iR^m{}_{j\cdot m}-p_jR^m{}_{i\cdot m})
       +p_i\Ric_{\cdot j}-p_j\Ric_{\cdot i}.
\end{eqnarray*}
The first line vanishes by symmetry. By (\ref{chi}),
\[
 X^m{}_{\cdot m}=-6(p_i\chi_j-p_j\chi_i).
\]
Integrate over $\varepsilon<F<1$. The flux on both boundaries
vanishes. In polar coordinates $y=rw$, $w\in\Sigma$, the volume
form is $r^{n-1}dr\wedge\mu$. The last expression is homogeneous of degree two. More precisely,
\[
 0=-6\left(\int_\varepsilon^1 r^{n+1}dr\right)
        \int_\Sigma(p_i\chi_j-p_j\chi_i)\mu.
\]
The radial factor is positive for $0<\varepsilon<1$, so
\begin{equation}\label{momentchi}
 \int_\Sigma(p_i\chi_j-p_j\chi_i)\,\mu=0.
\end{equation}
Applying the divergence theorem to $\chi_i\partial/\partial y^j$
gives $\int_B\chi_{i\cdot j}\Omega=\int_\Sigma\chi_i p_j\mu$.
The inner flux tends to zero as $\varepsilon^n$ by homogeneity.
Now (\ref{momentchi}) gives (\ref{mean}).
\qedend

\medskip
\proofmain{A}
Put $A_{ij}=(\chi_{i\cdot j}-\chi_{j\cdot i})/2$. Commuting vertical derivatives in (\ref{chi}), we obtain
\begin{eqnarray*}
 2(H_{ik\cdot j}-H_{jk\cdot i})
 &=&\chi_{i\cdot k\cdot j}+\chi_{k\cdot i\cdot j}
 -\chi_{j\cdot k\cdot i}-\chi_{k\cdot j\cdot i}\\
 &=&\chi_{i\cdot j\cdot k}-\chi_{j\cdot i\cdot k}
 =2A_{ij\cdot k}.
\end{eqnarray*}
Hence
\begin{equation}\label{skew}
 A_{ij\cdot k}=H_{ik\cdot j}-H_{jk\cdot i}
              =\Ric_{ik\cdot j}-\Ric_{jk\cdot i}.
\end{equation}
The last equality follows from (\ref{LS}) since the third derivatives
of $\Ric$ cancel. The functions $A_{ij}$ are homogeneous of degree
zero. For a scalar function $f$ on $\Sigma$ define its mean by
\[
 \langle f\rangle_\mu={\int_\Sigma f\,\mu\over\int_\Sigma\mu}.
\]
We take this mean componentwise in a fixed linear basis of $V$.
Since $A_{ij}(rw)=A_{ij}(w)$, polar integration gives
\[
 \int_B A_{ij}\,\Omega={1\over n}\int_\Sigma A_{ij}\,\mu,
 \qquad \int_B\Omega={1\over n}\int_\Sigma\mu.
\]
Lemma~\ref{average} therefore gives $\langle A_{ij}\rangle_\mu=0$.
The normalization is independent of the positive constant multiple
chosen for $\Omega$. To see uniqueness, suppose $f$ and $\widehat f$
have the same differential and mean. Then
\[
 d_\Sigma(f-\widehat f)=0,
 \qquad f-\widehat f=c,
 \qquad c=\langle f-\widehat f\rangle_\mu=0.
\]
The second equality follows from connectedness of $\Sigma$, which
holds for every $n\geq2$. Apply this argument to each component.

More explicitly, fix $w_0\in\Sigma$ and put
\[
 b_{ij}(w)=\int_{w_0}^w(H_{ik\cdot j}-H_{jk\cdot i})\,dy^k .
\]
The integrand is exactly $d_\Sigma A_{ij}$ by (\ref{skew}). For any
piecewise smooth path $\gamma$ from $w_0$ to $w$,
\[
 \int_\gamma d_\Sigma A_{ij}=A_{ij}(w)-A_{ij}(w_0).
\]
Thus the integral is path independent, without any assumption of
simple connectedness. This uses the fact that the given $H$ comes
from a Finsler metric, so the one-form is exact, not merely closed.
In dimension two the indicatrix is a circle; the same exactness
argument applies. Taking the mean gives
$\langle b_{ij}\rangle_\mu=-A_{ij}(w_0)$. Hence
\begin{equation}\label{normalize}
 A_{ij}(w)=b_{ij}(w)-
 {\int_\Sigma b_{ij}\,\mu\over\int_\Sigma\mu}.
\end{equation}
Equation (\ref{normalize}) is the reconstruction of the skew part:
its first term recovers the variation in direction, and its second
term fixes the otherwise undetermined constant skew matrix.
Together with (\ref{getchi}) below it recovers $\chi$ from $H$.
By (\ref{chi}) and $R^m{}_iy^i=0$ we have $\chi_i y^i=0$.
In fact, differentiating $R^m{}_iy^i=0$ with respect to $y^m$
and summing gives $R^m{}_{i\cdot m}y^i=-\Ric$, whereas
$\Ric_{\cdot i}y^i=2\Ric$. Differentiating $\chi_i y^i=0$ gives
$\chi_{j\cdot i}y^j=-\chi_i$. Euler's identity gives
$\chi_{i\cdot j}y^j=\chi_i$. Taking their sum and difference gives $H_{ij}y^j=0$ and
\begin{equation}\label{getchi}
 \chi_i=A_{ij}y^j.
\end{equation}
This proves the assertion. In particular, if $H=0$ then $A=0$
by (\ref{normalize}), and the converse implication from $\chi=0$
to $H=0$ follows from (\ref{chi}).
\qedend

\begin{cor}\label{einstein}
In dimension $n\geq2$, $\Ric_{ij}=(n-1)\lambda(x)g_{ij}$ is
equivalent to the two conditions
\[
 \Ric=(n-1)\lambda(x)F^2,\qquad \chi=0.
\]
\end{cor}
\proofstart
Suppose first that the tensor equation holds. Since $H_{ij}y^j=0$,
Euler's identity gives
\[
 \Ric={1\over2}\Ric_{\cdot i\cdot j}y^iy^j
     =\Ric_{ij}y^iy^j=(n-1)\lambda F^2.
\]
As $\lambda$ is independent of $y$, it follows that
\[
 H_{ij}=\Ric_{ij}-{1\over2}\Ric_{\cdot i\cdot j}
       =(n-1)\lambda\left(g_{ij}-{1\over2}(F^2)_{\cdot i\cdot j}\right)=0.
\]
Theorem~\ref{A} gives $\chi=0$. Conversely, if $\chi=0$ then
$H=0$ by (\ref{chi}), and half the vertical Hessian of the
scalar equation gives the tensor equation by (\ref{LS}).
\qedend

\section{Isotropic Ricci curvature and the Ricci--Schur lemma}\label{rigidity}
\subsection{A vanishing lemma on the indicatrix}
We first prove the fact about a single tangent space needed to
pass from the trace of $R_y$ to $R_y$ itself.

Let $(V,F)$ be a three-dimensional Minkowski space with indicatrix
$\Sigma$. Write $h$ for the restriction of the angular tensor $h_{ij}$
to $T_y\Sigma$; it agrees there with the restriction of $g_y$.
The ambient contravariant angular tensor is
$h^{ij}=g^{ij}-F^{-2}y^iy^j$. It is the inverse of $h$ on
angular covectors, not an inverse of the singular matrix $h_{ij}$
on the whole tangent space.
Fix a volume form $\Omega$ on $V$ and orient $\Sigma$ by the area
form $\mu_y(u,v)=\Omega(y,u,v)$.

\begin{lemma}\label{kernel}
Let $T_y:V\to V$ depend smoothly on $y\ne0$ and be positively
homogeneous of degree two. Suppose
\[
 T_yy=0,\qquad g_y(T_yu,v)=g_y(u,T_yv),\qquad
 \tr T_y=0.
\]
If $T^i{}_{j\cdot i}=0$, then $T=0$.
\end{lemma}

\proofstart
For a fixed $v\in V$, the vector field $X_v(y)=T_yv$ is tangent to the
level sets of $F$ and has zero divergence with respect to $\Omega$.
In the coordinates $y=rw$, $w\in\Sigma$, the volume form is
$r^2dr\wedge\mu$ and the angular component of $X_v$ is $rT_wv$.
If $e_a=\partial w/\partial u^a$, $T_wv=X^a(w)e_a$ and $\mu=m(u)du^1\wedge du^2$,
the divergence in polar coordinates is
\[
 {1\over r^2m}\partial_{u^a}(r^3mX^a)
 =r\,{1\over m}\partial_{u^a}(mX^a).
\]
It follows that $\Div_\mu(T_wv)=0$. On $\Sigma$,
\[
 \iota_{T_wv}\mu=m(X^1du^2-X^2du^1),\qquad
 d(\iota_{T_wv}\mu)=\Div_\mu(T_wv)\mu=0.
\]
This is the closed one-form to which we apply the next argument.

Choose an auxiliary Euclidean norm $|\cdot|$ on $V$. The map
$z\mapsto z/F(z)$ from $|z|=1$ to $\Sigma$ has inverse
$w\mapsto w/|w|$. Thus $\Sigma$ is diffeomorphic to $S^2$.
Every closed one-form on $S^2$ is exact (its integral along any
closed curve is zero by simple connectedness and Stokes' theorem).
We can therefore choose
$A:\Sigma\to V^*$ such that
\begin{equation}\label{primitive}
 dA_y(u)(v)=\mu_y(T_yv,u),\qquad u\in T_y\Sigma,\quad v\in V .
\end{equation}
Indeed, take the primitives for the vectors of a fixed basis of $V$
and normalize them to vanish at the same point. Let $p=d_y(F^2/2)$
on $\Sigma$. Then
\[
 p(y)(y)=1,\qquad dp_y(u)(v)=g_y(u,v),\qquad dA_y(u)(y)=0.
\]

\medskip
\noindent{\it A one-form on the indicatrix.}
Our aim is to write $-|T|_h^2\mu$ as the exterior derivative of
a one-form on $\Sigma$. Define
\begin{equation}\label{betaDef}
 \beta_y(u)=A(y)(T_yu),\qquad y\in\Sigma,\quad u\in T_y\Sigma .
\end{equation}
Here $T_yu$ is a vector in $V$ and $A(y)$ is a linear functional
on $V$. Thus $\beta_y(u)$ is a real number depending linearly on
$u$. In a fixed basis of $V$ this says simply
$\beta_y(u)=A_i(y)T^i{}_j(y)u^j$.

To compute $d\beta$, we would like to use (\ref{primitive}),
which gives $dA$ in terms of $T$. We can do this by writing
$\beta$ as a determinant involving $p,A$ and $dA$. The advantage
is that the second derivatives of $A$ then cancel.

\medskip
\noindent{\it The determinant of three covectors.}
For $\xi,\eta,\zeta\in V^*$ define the number
$[\xi,\eta,\zeta]$ by
\begin{equation}\label{dualvolume}
 \xi\wedge\eta\wedge\zeta=[\xi,\eta,\zeta]\,\Omega .
\end{equation}
Both sides are alternating three-forms on $V$. Since $\dim V=3$
and $\Omega\ne0$, the coefficient on the right is unique. As a
function of the three covectors it is alternating and trilinear.
This is the volume form on $V^*$ dual to $\Omega$.

For example, choose any basis $v_1,v_2,v_3$ of $V$, let
$\omega^1,\omega^2,\omega^3$ be the dual basis, and put
$c=\Omega(v_1,v_2,v_3)$. Evaluating (\ref{dualvolume}) on that
basis gives
\[
 [\xi,\eta,\zeta]={1\over c}
 \det\left(\begin{array}{ccc}
 \xi(v_1)&\xi(v_2)&\xi(v_3)\\
 \eta(v_1)&\eta(v_2)&\eta(v_3)\\
 \zeta(v_1)&\zeta(v_2)&\zeta(v_3)
 \end{array}\right),\qquad
 [\omega^1,\omega^2,\omega^3]={1\over c}.
\]
In particular, in a basis with $c=1$ the bracket is the ordinary
determinant of the three rows of components.

\medskip
\noindent{\it The determinant formula for $\beta$.}
We claim that
\begin{equation}\label{betadet}
 \beta_y(u)=[p(y),A(y),dA_y(u)].
\end{equation}
For fixed $u$, the last row represents the covector
$v\mapsto\mu_y(T_yv,u)$ from (\ref{primitive}).
To check the formula, choose a positively oriented $h$-orthonormal
basis $e_1,e_2$ of $T_y\Sigma$. Set $\rho=\mu_y(e_1,e_2)>0$.
Self-adjointness and the trace condition give
\[
 T_ye_1=a e_1+b e_2,\qquad T_ye_2=b e_1-a e_2 .
\]
Use $e_1,e_2,y$ as a basis of $V$. Its volume is
$\Omega(e_1,e_2,y)=\Omega(y,e_1,e_2)=\rho$. Write
$A_1=A(y)(e_1)$, $A_2=A(y)(e_2)$ and $A_3=A(y)(y)$.
Then $p(y)=(0,0,1)$, and (\ref{primitive}) gives, for example,
\[
 dA_y(e_1)(e_1)=\mu_y(ae_1+be_2,e_1)=-b\rho,\qquad
 dA_y(e_1)(e_2)=a\rho .
\]
Thus, for $u=u^1e_1+u^2e_2$,
\[
 dA_y(u)=\rho(-bu^1+au^2,\,au^1+bu^2,\,0).
\]
Expanding along the first row gives
\begin{eqnarray*}
 [p(y),A(y),dA_y(u)]
 &=&{1\over\rho}\det\left(\begin{array}{ccc}
 0&0&1\\ A_1&A_2&A_3\\
 \rho(-bu^1+au^2)&\rho(au^1+bu^2)&0
 \end{array}\right)\\
 &=&A_1(au^1+bu^2)+A_2(bu^1-au^2)\\
 &=&A(y)(T_yu).
\end{eqnarray*}
This proves (\ref{betadet}).

\medskip
\noindent{\it Computing the exterior derivative.}
We now prove
\begin{equation}\label{stokes}
 d\beta=-|T|_h^2\mu ,
\end{equation}
where $|T|_h^2=|T_ye_1|_h^2+|T_ye_2|_h^2=2(a^2+b^2)$.
First differentiate (\ref{betadet}) in the fixed vector space
$V^*$. For tangent vector fields $X,Y$ on $\Sigma$,
\[
 d\beta(X,Y)=X(\beta(Y))-Y(\beta(X))-\beta([X,Y]).
\]
Here $[X,Y]$ denotes the Lie bracket of vector fields.
The terms involving second derivatives of $A$ add up to zero since
\[
 X(dA(Y))-Y(dA(X))-dA([X,Y])=0 .
\]
The two terms with a derivative on the middle row are equal
after interchanging the last two rows in one of them. Hence
\begin{eqnarray*}
 d\beta(X,Y)&=&[dp(X),A,dA(Y)]-[dp(Y),A,dA(X)]\\
 &&{}+2[p,dA(X),dA(Y)] .
\end{eqnarray*}
Only now do we evaluate at $y$ in the basis $e_1,e_2,y$.
Since $dp_y(u)(v)=g_y(u,v)$, the rows are
\[
 \begin{array}{ll}
 dp_y(e_1)=(1,0,0),&dA_y(e_1)=\rho(-b,a,0),\\
 dp_y(e_2)=(0,1,0),&dA_y(e_2)=\rho(a,b,0).
 \end{array}
\]
The first two brackets, before subtraction, both equal $-bA_3$.
The last bracket, before multiplication by two, equals
$\rho\det\left(\begin{array}{rr}-b&a\\ a&b\end{array}\right)
=-\rho(a^2+b^2)$. Consequently
\[
 d\beta_y(e_1,e_2)=-2\rho(a^2+b^2)
                   =-|T|_h^2\mu_y(e_1,e_2).
\]
This proves
(\ref{stokes}). Since $\Sigma$ is compact without boundary, Stokes' theorem gives
\[
 0=\int_{\partial\Sigma}\beta=\int_\Sigma d\beta
   =-\int_\Sigma |T|_h^2\mu.
\]
The integrand is nonnegative and continuous and $\mu$ is positive.
Hence $a=b=0$ everywhere. Together with $T_ww=0$ this gives
$T_w=0$ on $\Sigma$. Finally $T_y=F(y)^2T_{y/F(y)}=0$.
\qedend

\begin{prop}\label{scalar}
A three-dimensional Finsler metric has scalar flag curvature if
and only if $3\chi_k+2F^2K_{\cdot k}=0$, where $K=\Ric/(2F^2)$.
\end{prop}
\proofstart
For scalar flag curvature the tensor in (\ref{split}) vanishes.
Equation (\ref{div}) gives the stated identity. Conversely the
identity gives $T^m{}_{k\cdot m}=0$, so Lemma~\ref{kernel} implies
$T=0$ at each point. This is precisely scalar flag curvature.
For comparison, Li and Shen \cite[Theorem 1.1]{Iso} show that
for a spray already of scalar curvature, vanishing $\chi$ is
equivalent to isotropic curvature. Here we deduce scalar flag
curvature from the differential identity itself.
\qedend

\subsection{The three-dimensional case}
The examples in \cite{HVF} show that one cannot simply omit
$\chi=0$ from the pair of hypotheses below.
\begin{lemma}[Ricci--Schur]\label{riccischur}
Let $F$ be a Finsler metric on a connected manifold of dimension
$n=3$. If $\Ric_{ij}=(n-1)\lambda(x)g_{ij}$, then $\lambda$
is constant. Equivalently, the conditions
\[
 \Ric=(n-1)\lambda(x)F^2,\qquad \chi=0
\]
imply that $\lambda$ is constant.
\end{lemma}
\proofstart
By Corollary~\ref{einstein} it suffices to work with the latter
 two conditions. Let $T$ be the tensor in (\ref{split}), with
$K=\lambda(x)$. By (\ref{div}), $T^m{}_{k\cdot m}=0$.
Lemma~\ref{kernel} now gives
\[
 R^i{}_k=\lambda(F^2\delta^i_k-y^iy_k).
\]
Differentiating this formula gives
\[
 R^i{}_{k\cdot l}=\lambda(2y_l\delta^i_k-\delta^i_l y_k-y^i g_{kl}).
\]
The terms containing $g_{kl}$ cancel upon skew symmetrization.
Hence
\[
 Q^i{}_{kl}={1\over3}(R^i{}_{k\cdot l}-R^i{}_{l\cdot k})
           =\lambda(\delta^i_k y_l-\delta^i_l y_k).
\]
By (\ref{parallel}), only $\lambda$
is differentiated in (\ref{bianchi}). Setting $i=k$ and summing,
we get, with $\lambda_j=\partial\lambda/\partial x^j$,
\[
 0=(n-1)\lambda_j y_l+
 (\lambda_l y_j-\lambda_j y_l)-(n-1)\lambda_l y_j
 =(n-2)(\lambda_j y_l-\lambda_l y_j).
\]
Here $n=3$. Multiplying by $y^l$ gives
$F^2\lambda_j=(\lambda_l y^l)y_j$. Choose any nonzero $y$ in
the kernel of $d\lambda_x$. Then $F^2\lambda_j=0$ for every $j$.
Connectedness gives the conclusion.
\qedend

\medskip
\proofmain{B}
Suppose (i) holds. Contracting (\ref{LS}) first with $y^j$ and
then with $y^iy^j$, we obtain
\[
 \Ric_{\cdot i}=2\Ric_{ij}y^j=2s y_i,\qquad \Ric=sF^2.
\]
A priori $s$ may depend on direction. Differentiating the second
identity gives
\[
 2s y_i=\Ric_{\cdot i}=F^2s_{\cdot i}+2s y_i.
\]
Since $F>0$ and the punctured tangent space is connected,
$s$ depends only on $x$, and (ii)
holds with $\lambda=s/2$. This argument works in any dimension
at least two with $s=g^{ij}\Ric_{ij}/n$.

Under (ii), Corollary~\ref{einstein} gives $K=\lambda(x)$ and
$\chi=0$. Proposition~\ref{scalar} gives scalar flag curvature
with value $\lambda(x)$, and Lemma~\ref{riccischur} gives (iii).
Conversely, (iii) gives $T=0$ and $K=\lambda$. Equation
(\ref{div}) yields $\chi=0$, so $H=0$ and (\ref{LS}) gives
$\Ric_{ij}=2\lambda g_{ij}$. Taking the trace gives (i).
\qedend

\subsection{The Ricci--Schur lemma in dimension $n\geq3$}
\proofmain{SchurAll}
By Corollary~\ref{einstein}, $\Ric=(n-1)\lambda(x)F^2$ and
$\chi=0$. We need no assumption on the flag curvature.

\medskip
\noindent{\it Step 1. Contract the Bianchi identity.}
Write $\lambda_k=\partial\lambda/\partial x^k$ and
$\lambda_0=\lambda_jy^j$. In (\ref{bianchi}) set $i=l=m$,
sum over $m$ and contract with $y^j$. By (\ref{parallel}),
\begin{eqnarray*}
 0&=&Q^m{}_{km|j}y^j+(Q^m{}_{mj}y^j)_{|k}
                         +(Q^m{}_{jk}y^j)_{|m}\\
  &=&Q^m{}_{km|j}y^j+\Ric_{|k}-R^m{}_{k|m}.
\end{eqnarray*}
Since $\chi=0$, (\ref{Qtrace}) gives
\[
 Q^m{}_{km}=-{1\over2}\Ric_{\cdot k}=-(n-1)\lambda y_k.
\]
Using $y_{k|j}=0$ and $\delta_k F^2=0$ we get
\begin{eqnarray*}
 R^m{}_{k|m}&=&(n-1)(F^2\lambda_k-\lambda_0y_k),\\
 \big(\lambda(F^2\delta^m_k-y^my_k)\big)_{|m}
 &=&F^2\lambda_k-\lambda_0y_k.
\end{eqnarray*}
Subtracting the two identities gives
\begin{equation}\label{schurdiv}
 T^m{}_{k|m}=(n-2)(F^2\lambda_k-\lambda_0y_k).
\end{equation}

\medskip
\noindent{\it Step 2. Integrate the left side.}
Work in a base coordinate chart and use the constant fiber measure
$dy=dy^1\cdots dy^n$. Fix $0<a<1$ and set
$A_x=\{y:a<F(x,y)<1\}$. The following calculation holds on
every such shell. From (\ref{div}) and self-adjointness,
\[
 T^m{}_{k\cdot m}=0,\qquad
 F_{\cdot m}T^m{}_k=F^{-1}g_y(y,T_y\partial_{x^k})=0.
\]
Thus for any smooth scalar function $f$ on the closed shell,
\begin{equation}\label{testcolumn}
 \int_{A_x} f_{\cdot m}T^m{}_k\,dy
 =\int_{A_x}(fT^m{}_k)_{\cdot m}\,dy=0.
\end{equation}
Indeed, each column is tangent to both boundary components.
Taking $f=y^b$ gives $\int_{A_x}T^b{}_k\,dy=0$ for every $b,k$.

To differentiate this zero integral, fix $j$ and vary $x$ along
$x(t)=x+t e_j$. Solve
\[
 {dY^b\over dt}=-N^b_j(x(t),Y),\qquad Y(0,y)=y.
\]
Since $dF(x(t),Y)/dt=\delta_j F=0$, the flow maps $A_x$
onto $A_{x(t)}$ for small $t$. Its Jacobian $J=\det D_yY$
satisfies $J(0,y)=1$ and $J'(0,y)=-N^b_{j\cdot b}$.
Changing variables before differentiating gives
\begin{eqnarray*}
 \partial_{x^j}\int_{A_x} f\,dy
 &=&\left.{d\over dt}\right|_{t=0}
 \int_{A_x} f(x(t),Y(t,y))J(t,y)\,dy\\
 &=&\int_{A_x}(\delta_j f-N^b_{j\cdot b}f)\,dy .
\end{eqnarray*}
The compact shell stays away from the zero section, so all
differentiations are justified by smoothness.

Put $\tau=N^b_b$ in this chart. Commuting vertical derivatives
gives
\[
 N^b_{j\cdot b}=G^b_{\cdot j\cdot b}
               =\tau_{\cdot j}=\Gamma^b_{jb}.
\]
Apply the transport formula to $f=T^j{}_k$ and sum over $j$.
Using (\ref{testcolumn}) with $f=\tau$ yields
\[
 \int_{A_x}\delta_j T^j{}_k\,dy
 =\int_{A_x}\tau_{\cdot j}T^j{}_k\,dy=0.
\]
The two connection terms also have zero integral. In fact,
\[
 \Gamma^j_{bj}T^b{}_k=\tau_{\cdot b}T^b{}_k,\qquad
 \Gamma^b_{kj}T^j{}_b=(N^b_k)_{\cdot j}T^j{}_b.
\]
Use (\ref{testcolumn}) first with $\tau$ and then with $N^b_k$
for each fixed $b$. We conclude that
\begin{equation}\label{horizontalmean}
 \int_{A_x} T^j{}_{k|j}\,dy
 =\int_{A_x}(\delta_jT^j{}_k+\Gamma^j_{bj}T^b{}_k
                        -\Gamma^b_{kj}T^j{}_b)\,dy=0 .
\end{equation}

\medskip
\noindent{\it Step 3. Integrate the right side.}
Write $v=\int_{B_x}dy$, where $B_x=\{F(x,y)<1\}$.
Polar integration gives $\int_{B_x}F^2dy=nv/(n+2)$.
Since $(1-F^2)y^j$ vanishes on $\partial B_x$, we have
\[
 0=\int_{B_x}\big((1-F^2)y^j\big)_{\cdot k}\,dy
 =\delta^j_k\left(v-{nv\over n+2}\right)
                 -2\int_{B_x}y^j y_k\,dy .
\]
The inner flux on $F=\varepsilon$ is $O(\varepsilon^n)$.
Both $F^2$ and $y^jy_k$ have degree two, so passing from the
ball to the shell multiplies both integrals by $1-a^{n+2}$.
Equations (\ref{schurdiv}) and (\ref{horizontalmean}) now yield
\[
 0=(n-2)\int_{A_x}(F^2\lambda_k-\lambda_jy^j y_k)\,dy
   ={(n-2)(n-1)(1-a^{n+2})v\over n+2}\lambda_k .
\]
All factors multiplying $\lambda_k$ are positive. Hence
$d\lambda=0$, and connectedness gives the assertion.
\qedend

\section{Determination of the Riemann curvature by the Ricci tensor}\label{comparison}
Throughout the remaining sections, $\dim M=3$. Fix $x\in M$ and
put $V=T_xM$. Suppose we know the norm $F_x$ and the tensor
$\Ric_{ij}(x,y)$ for every $y\ne0$ in $V$. The trace of $R_y$
is already known, since $\Ric=\Ric_{ij}y^iy^j$. It remains to
recover $T_y=R_y-\Ric\,h_y/2$. Proposition~\ref{direct} shows
that this is a uniqueness problem for a linear differential
equation on the indicatrix.

Write
\[
 s={1\over3}g^{ij}\Ric_{ij},\qquad
 P_{ij}=\Ric_{ij}-s g_{ij},\qquad
 q={\Ric\over F^2}=s+{P_{ij}y^iy^j\over F^2}.
\]
Here $s$ is the mean of the three eigenvalues at $y$, distinct
from the average over directions in (\ref{normalize}).
In the Riemannian case contraction of the formula in the
introduction gives, with $P^a{}_b=g^{ai}P_{ib}$,
\begin{equation}\label{classical}
 R^i{}_k={\Ric\over2}h^i{}_k+
 F^2\left(h^i{}_a P^a{}_b h^b{}_k+
 {P_{ab}y^ay^b\over 2F^2}h^i{}_k\right).
\end{equation}
Indeed, the angular trace of $hPh$ is $-P_{ab}y^ay^b/F^2$.
The expression in parentheses is its trace-free part on the
two-dimensional angular plane.

\medskip
For an angular, self-adjoint, trace-free endomorphism $U$ of
degree two, set
\[
 b_i=U^m{}_{i\cdot m},\qquad
 ({\cal L}U)_{ij}={1\over2}(b_{i\cdot j}+b_{j\cdot i}).
\]
The covector $b$ has degree one and $b_i y^i=0$. Hence
$({\cal L}U)_{ij}y^j=0$. Specifying $U$ on $\Sigma=\{F=1\}$
specifies its extension by homogeneity, with $U_y y=0$.

\begin{prop}\label{direct}
The Riemann curvature is $R^i{}_k=\Ric\,h^i{}_k/2+T^i{}_k$,
where $T$ is the unique smooth angular, self-adjoint, trace-free
endomorphism of degree two satisfying, on $T_y\Sigma$,
\begin{equation}\label{directeq}
 ({\cal L}T)_{ij}
 = y^a P_{ia\cdot j}-2P_{ij}+2P_{ab}y^ay^b g_{ij}.
\end{equation}
Both sides are evaluated on two tangent vectors after differentiation.
\end{prop}
\proofstart
Since $H_{ij}y^j=0$, (\ref{LS}) and homogeneity give
\[
 {1\over2}\Ric_{\cdot i}=\Ric_{ia}y^a,\qquad
 {1\over2}\Ric_{\cdot i\cdot j}=\Ric_{ij}+y^a\Ric_{ia\cdot j}.
\]
In particular $y^a\Ric_{ia\cdot j}=-H_{ij}$. For $U=T$,
(\ref{div}) becomes
\[
 b_i=-3\chi_i-F^2 q_{\cdot i}
     =-3\chi_i-\Ric_{\cdot i}+2q y_i.
\]
Take the symmetric vertical derivative and restrict to the angular
plane. Terms containing $y_i$ or $y_j$ drop out, giving
\begin{eqnarray*}
 ({\cal L}T)_{ij}
 &=&-3H_{ij}-\Ric_{\cdot i\cdot j}+2qg_{ij}\\
 &=&y^a\Ric_{ia\cdot j}-2\Ric_{ij}+2qg_{ij}.
\end{eqnarray*}
Now $y^ag_{ia\cdot j}=0$ and $s_{\cdot j}y_i$ vanishes on
restriction. Substitution gives (\ref{directeq}).

For uniqueness let $U$ be the difference of two solutions.
Write $b_i=U^m{}_{i\cdot m}$. Differentiating $b_i y^i=0$ and
using homogeneity gives
\[
 2({\cal L}U)_{ij}y^j=b_i-b_i=0 .
\]
Thus vanishing on $T_y\Sigma\times T_y\Sigma$ implies vanishing
on $V\times V$, since $V=T_y\Sigma\oplus\R y$ for $y\in\Sigma$.
Degree zero extends this identity to all $y\ne0$. Consequently
$B_{ij}:=b_{i\cdot j}$ is skew and
\[
 B_{ij\cdot k}
 =({\cal L}U)_{ik\cdot j}-({\cal L}U)_{jk\cdot i}=0
\]
by the calculation in (\ref{skew}). Therefore $B$ is constant
and $b_i=B_{ij}y^j$ by Euler's identity. The field $p_iU^m{}_j-p_jU^m{}_i$
is tangent to the level sets of $F$ and has divergence
$p_i b_j-p_j b_i$ by self-adjointness. Integration over a shell,
as in Lemma~\ref{average}, gives
\[
 0=\int_\Sigma(p_i b_j-p_j b_i)\mu
   ={\rm vol}(B_x)(B_{ji}-B_{ij})
\]
where $B_x$ is the unit ball. In the last equality we used the
divergence theorem for $y^a\partial/\partial y^i$,
\[
 \int_\Sigma p_i y^a\,\mu
 =\int_{B_x}{\partial y^a\over\partial y^i}\,\Omega
 =\delta_i^a\,{\rm vol}(B_x).
\]
Since $B$ is skew, $B=0$. Hence $b=0$ and
Lemma~\ref{kernel} gives $U=0$.
\qedend

\section{Two reconstruction formulas on the indicatrix}\label{formulas}
Equation (\ref{directeq}) uses only $P$ and its first vertical
derivative as data. It avoids a separate computation of $\chi$.
It still requires solving an equation on the entire indicatrix.

\subsection{The vertical divergence on the indicatrix}
We now treat separately the two hypotheses in Lemma~\ref{riccischur}.
Only a first derivative is needed in place of the second-order
operator in Proposition~\ref{direct}.

Fix $x$ and let $\Sigma=\{w:F(x,w)=1\}$. For each $w$ let
$U_w$ be a trace-free self-adjoint endomorphism of $T_w\Sigma$.
Extend it by $U_ww=0$ and $\widetilde U_{rw}=r^2U_w$, $r>0$.
For a smooth field $U$ of this kind set
\[
 (D U)_k(w)=\left.{\partial\widetilde U^m{}_k\over\partial y^m}
                 \right|_{y=w}.
\]
This covector annihilates $w$, since differentiating
$\widetilde U^m{}_k y^k=0$ gives
$(D U)_k w^k=-\tr U_w=0$. Thus it is determined by its restriction
to $T_w\Sigma$. Conversely, we extend a one-form on $\Sigma$ to
$V$ at $w$ by requiring it to annihilate $w$.

For clarity, let $w=w(u^1,u^2)$ parametrize $\Sigma$ and set
$e_a=\partial w/\partial u^a$. Thus $F(x,w(u))=1$.
Write $U_we_b=U^a{}_b e_a$ and $\mu=m(u)du^1\wedge du^2$
in an oriented chart. For each fixed $v\in V$, define $v^b(u)$ by
\[
 h_w v=v-F_{\cdot i}(w)v^i w=v^b(u)e_b .
\]
In the coordinates $y=rw(u)$ the vector $\widetilde U_yv$
has radial component zero and angular components $rU^a{}_b v^b$.
Taking its divergence at $r=1$ gives
\begin{equation}\label{localD}
 (DU)_w(v)={1\over m(u)}{\partial\over\partial u^a}
                 \left(m(u)U^a{}_b(u)v^b(u)\right).
\end{equation}
The components $v^b(u)$ vary with $u$ even though the ambient
vector $v$ is fixed. This distinction matters in using the formula.

Lemma~\ref{kernel} says that $D$ is one-to-one. Write
$\mathcal{P}_x$ for its inverse on its image. In other words,
$\mathcal{P}_x\eta$ is the unique field $U$ satisfying $D U=\eta$
whenever such a field exists. This linear operator depends only
on the norm $F_x$. We give an integral description below.

\subsection{Isotropic Ricci curvature or vanishing $\chi$-curvature}
\begin{prop}\label{cases}
In dimension three put $r=F(x,y)$ and $w=y/r$.
The following formulas hold for every $y\ne0$.

\smallskip
\noindent (i) If $\Ric=2c(x)F^2$, then
\begin{equation}\label{caseRic}
 R^i{}_k(x,y)=c(x)(F^2\delta^i_k-y^iy_k)
       -3r^2[\mathcal{P}_x(\chi|_{T\Sigma})]^i{}_k(w).
\end{equation}

\noindent (ii) If $\chi=0$, then
\begin{equation}\label{caseChi}
 R^i{}_k(x,y)={\Ric(x,y)\over2}h^i{}_k(y)
       -r^2[\mathcal{P}_x(d_\Sigma\Ric)]^i{}_k(w).
\end{equation}
Here $d_\Sigma\Ric$ means the differential of
$w\mapsto\Ric(x,w)$ on $\Sigma$.
\end{prop}

\proofstart
Let $U=T|_\Sigma$ in (\ref{split}). On the punctured tangent space
we have $\Ric=2KF^2$, whence
\[
 \Ric_{\cdot k}=2F^2 K_{\cdot k}+4K y_k.
\]
At $w\in\Sigma$ the last term vanishes on $T_w\Sigma$.
Consequently (\ref{div}) gives
\[
 D U=-3\chi|_{T\Sigma}-d_\Sigma\Ric.
\]
In (i), $\Ric|_\Sigma=2c(x)$ is constant, so $D U=-3\chi|_{T\Sigma}$.
In (ii), $D U=-d_\Sigma\Ric$. In particular each argument of
$\mathcal{P}_x$ in the two formulas belongs to the image of $D$.
Now use
\[
 R^i{}_k(x,y)={\Ric(x,y)\over2}h^i{}_k(y)+r^2U^i{}_k(w).
\]
This proves both assertions.
\qedend

In (i) the correction vanishes on the whole indicatrix precisely
when $\chi=0$. In (ii) it vanishes precisely when $\Ric$ is constant
on $\Sigma$, since $\Sigma$ is connected. If both hypotheses hold,
we obtain $R^i{}_k=c(x)(F^2\delta^i_k-y^iy_k)$, and
Lemma~\ref{riccischur} gives constancy of $c$ on each connected
component. Neither formula requires an inverse on arbitrary
one-forms.

As a check on the coefficient in (\ref{caseChi}), take a
Riemannian metric and an orthonormal Ricci eigenbasis with
eigenvalues $s_1,s_2,s_3$. At $w=e_1$, (\ref{classical}) gives
\[
 R_w e_2={s_1+s_2-s_3\over2}e_2,\qquad
 R_w e_3={s_1+s_3-s_2\over2}e_3.
\]
In fact, on the round sphere put $f(w)=S(w,w)$ and
$U=hSh+(f-3s)h/2$, using $S$ as an endomorphism.
For a unit tangent vector $v$, the tangential derivative of
$hSh$ in direction $v$ is
$-v\otimes(hSw)^*-(hSw)\otimes v^*$, where the star denotes
the metric dual. This follows by differentiating
$h={\rm Id}-w\otimes w^*$ and projecting onto the tangent plane.
Taking the divergence over two orthonormal
directions gives $-3hSw$. The scalar term contributes
$\nabla f/2=hSw$. Hence $D U=-d_\Sigma f$, since the cone area is round
area and $U$ has zero trace. Indeed, in an orthonormal tangent
frame the radial part of the ambient divergence is
$-\tr U=0$ and the tangential part is the intrinsic divergence. This verifies the sign
and factor in (\ref{caseChi}) directly. Notice that
$(d_\Sigma f)_{e_1}=0$ even when $s_2\ne s_3$.

\subsection{An integral representation of $\mathcal{P}_x$}
We next express the inverse of $D$ on its image by integrals over
$\Sigma$. In particular, the resulting expression for
(\ref{caseChi}) requires only the values of $\Ric$ on $\Sigma$.

For a smooth map $Z:\Sigma\to V$, let $B_Z$ be the trace-free
symmetric part of $h_w\circ dZ_w$ on $T_w\Sigma$, where $h_w$
projects onto that plane. Thus, writing $M=h_w\circ dZ_w$,
\[
 B_Z={M+M^*\over2}-{\tr M\over2}{\rm Id}.
\]
Use the inner product $(U,W)=\int_\Sigma\tr(UW)\mu$ on these
fields. If $D U=\eta$, integration by parts gives
\begin{equation}\label{pair}
 (U,B_Z)=-\int_\Sigma\eta(Z)\mu.
\end{equation}
Indeed, choose a fixed basis $v_j$ of $V$ and write $Z=Z^jv_j$.
By (\ref{localD}),
$\Div_\mu(Uv_j)=\eta(v_j)$. In an orthonormal tangent frame
$e_1,e_2$, self-adjointness and $\tr U=0$ give
\[
 dZ^j(Uv_j)=\sum_{a=1}^2g_w(UdZ(e_a),e_a)
 =\tr(UM)=\tr(UB_Z).
\]
Here $U$ kills the radial part of $dZ(e_a)$ and its pairing with
the skew part of $M$ vanishes. The product rule gives
\[
 \Div_\mu(UZ)=\eta(Z)+dZ^j(Uv_j)=\eta(Z)+\tr(U B_Z).
\]
Integrate over the closed surface $\Sigma$.

Choose a countable family of smooth maps dense in the $C^1$ norm,
for example vector polynomials with rational coefficients restricted
to $\Sigma$. Such approximation follows by extending a smooth map
to a box using radial projection and a cutoff, then approximating
it and its first derivatives by Bernstein polynomials. Apply
Gram--Schmidt to the corresponding $B_Z$, discarding zero
remainders. Apply the same linear combinations to the maps $Z$,
so that the resulting orthonormal fields have the form $B_{Z_j}$.
For $\eta$ in the image of $D$,
(\ref{pair}) gives every Fourier coefficient of the solution.
By Lemma~\ref{complete} below, we obtain
\begin{equation}\label{series}
 \mathcal{P}_x\eta=-\sum_{j=1}^\infty
 \left(\int_\Sigma\eta(Z_j)\mu\right) B_{Z_j}.
\end{equation}
For $\eta=d_\Sigma\Ric$ one can use
\[
 \int_\Sigma\eta(Z_j)\mu
 =-\int_\Sigma\Ric\,\Div_\mu(h_w Z_j)\mu.
\]
\par
The series converges in mean square. Let $S_N$ denote its partial
sum and $U=\mathcal{P}_x\eta$. Extend each endomorphism by zero
on the radial line. For a disk $D_\epsilon(w)$ and any component
in a fixed basis of $V$, Cauchy--Schwarz gives
\[
 \left|{\int_{D_\epsilon(w)}(S_N-U)^i{}_k\,\mu
                \over\mu(D_\epsilon(w))}\right|
 \leq {C\|S_N-U\|_2\over\sqrt{\mu(D_\epsilon(w))}}.
\]
The constant is uniform by compactness. Since $U$ is smooth,
\[
 U^i{}_k(w)=\lim_{\epsilon\to0}\lim_{N\to\infty}
 {1\over\mu(D_\epsilon(w))}
 \int_{D_\epsilon(w)}(S_N)^i{}_k\,\mu .
\]
The order of the limits avoids any assumption of pointwise
convergence of the series.

\medskip
\begin{lemma}\label{complete}
The fields $B_{Z_j}$ form a complete orthonormal system in the
space of square-integrable, trace-free, self-adjoint endomorphisms
of $T\Sigma$ with the inner product defined above.
\end{lemma}
\proofstart
Let $W$ be a square-integrable trace-free self-adjoint angular
field perpendicular to each $B_{Z_j}$. By the $C^1$ density above,
$(W,B_Z)=0$ for every smooth $Z$. Taking $Z=fv$ for a constant $v\in V$ gives
\[
 0=\int_\Sigma df(Wv)\mu=\int_\Sigma df\wedge\alpha_v,
 \qquad \alpha_v(u)=\mu(Wv,u).
\]
Thus the $V^*$-valued form $\alpha(u)(v)=\alpha_v(u)$ is closed
in the weak sense. We explain how to use the proof of
Lemma~\ref{kernel} at this regularity.

Identify $\Sigma$ with the round sphere by radial projection.
Approximate $\alpha$ in $L^2$ by smooth closed forms $\alpha_j$.
For detail, average the pullbacks $Q^*\alpha$ over rotations
$Q$ with a smooth nonnegative weight of integral one supported
in a neighborhood of the identity shrinking to the identity.
Each average is closed by the displayed test identity. It is smooth
because a change of rotation variable transfers derivatives to the
weight. More explicitly, pulling the average back by a rotation
$P$ replaces the weight $\phi(Q)$ by $\phi(QP^{-1})$ in the
integral with invariant rotation measure. Local smooth choices of
$P$ moving a fixed point to nearby points give smooth coefficients.
Convergence in $L^2$ follows first for continuous forms by uniform
continuity and then by density, since rotations preserve the round
$L^2$ norm. The smooth metrics and positive area forms on this
compact surface give equivalent norms.

Write $\alpha_j=dA_j$ with each component of $A_j$ of mean
zero. The Poincar\'e inequality gives
\[
 \|A_j-A_k\|_2\le C\|\alpha_j-\alpha_k\|_2 .
\]
Hence $A_j\to A$ in $L^2$ for a map $A$ with weak differential
$\alpha$. To pass to the limit in Stokes' formula define, for
tangent vectors $u,v$ and a $V^*$-valued one-form $\gamma$,
\begin{eqnarray*}
 L(B,\gamma)(u,v)&=&[dp(u),B,\gamma(v)]-[dp(v),B,\gamma(u)],\\
 Q(\gamma)(u,v)&=&2[p,\gamma(u),\gamma(v)].
\end{eqnarray*}
For the smooth primitives define one-forms $\beta_j$ by
\[
 (\beta_j)_y(u)=[p(y),A_j(y),(\alpha_j)_y(u)],
\]
using the determinant in (\ref{dualvolume}). The product rule
used after (\ref{betadet}) applies because $\alpha_j=dA_j$.
Stokes' theorem therefore gives
\[
 0=\int_\Sigma d\beta_j
 =\int_\Sigma\{L(A_j,\alpha_j)+Q(\alpha_j)\}.
\]
The bounds
\begin{eqnarray*}
 \|L(A_j,\alpha_j)-L(A,\alpha)\|_1
 &\leq&C\big(\|A_j-A\|_2\|\alpha_j\|_2+
                 \|A\|_2\|\alpha_j-\alpha\|_2\big),\\
 \|Q(\alpha_j)-Q(\alpha)\|_1
 &\leq&C(\|\alpha_j\|_2+\|\alpha\|_2)\|\alpha_j-\alpha\|_2
\end{eqnarray*}
follow from Cauchy--Schwarz. Both right sides tend to zero.
The algebraic calculation in (\ref{stokes}) applies almost
everywhere to $\alpha(u)(v)=\mu(Wv,u)$ and gives
\[
 L(A,\alpha)=0,\qquad Q(\alpha)=-|W|_h^2\mu .
\]
Thus $\int_\Sigma|W|_h^2\mu=0$ and $W=0$ almost everywhere.
This proves completeness and hence (\ref{series}).
\qedend

\section{Examples and the role of directional data}\label{examples}
We first give a condition under which the Riemannian formula
holds at a point. We then apply (\ref{caseRic}) to the metrics
of \cite{HVF}. The final example shows why Proposition~\ref{direct}
uses the whole indicatrix.

\subsection{A Euclidean norm at one point}
There is a useful special case of (\ref{classical}). Suppose at
one point $x$ that $F_x$ is Euclidean and $\Ric_{ij}(x,y)=S_{ij}$
is independent of $y$. Then (\ref{classical}) holds at $x$ even
if the metric is Finsler elsewhere. Indeed, in orthonormal
coordinates let $J$ be the right side of (\ref{classical}).
Expanding the projections gives
\[
 J^i{}_k=|y|^2 S_{ik}+S_{ab}y^ay^b\delta^i_k
 -y^i S_{ka}y^a-y_k S_{ia}y^a
 -{3s\over2}(|y|^2\delta^i_k-y^iy_k).
\]
To check the divergence put $z_k=S_{ka}y^a$. The five terms give
\[
 J^m{}_{k\cdot m}
 =2z_k+2z_k-4z_k-(z_k+3s y_k)
       -{3s\over2}(2y_k-4y_k)=-z_k.
\]
Since $\Ric=S_{ab}y^ay^b$, (\ref{LS}) gives $H=0$, and
Theorem~\ref{A} gives $\chi=0$. Thus (\ref{chi}) gives the same
divergence for $R$. Their traces agree, so Lemma~\ref{kernel}
applied to $R-J$ proves the assertion.

\subsection{The spherically symmetric Einstein metrics}
We apply (\ref{caseRic}) to the metrics of Heefer, Villase\~nor
and Fuster \cite[Theorem 1.1]{HVF}. In the coordinates used there,
the distance from the center is $|x|$. Their uniqueness theorem
implies that a constant $\Lambda$ gives a Riemannian metric of
sectional curvature $\Lambda(0)/2$ near the center
\cite[Corollary 1.2]{HVF}. We consider the other case.

\begin{prop}\label{radial}
Let $F$ be a reversible real-analytic spherically symmetric Finsler
metric on a ball about $0$ in $\R^3$ with
$\Ric=\Lambda(|x|^2)F^2$. Suppose $\Lambda$ is real analytic and
nonconstant near zero. Then $H(0,\cdot)=\chi(0,\cdot)=0$.
There is an $\epsilon>0$ such that, for $0<|x|<\epsilon$,
\[
 H(x,\cdot)\ne0,\qquad \chi(x,\cdot)\ne0.
\]
At each such $x$ there is a unit pole $w$ for which the two
extreme flag curvatures lie strictly on opposite sides of
$\Lambda(|x|^2)/2$.
\end{prop}
\proofstart
Every rotation fixing $y\ne0$ preserves $\chi(0,y)$.
Thus this covector is proportional to the Euclidean dual of $y$.
Since $\chi_i y^i=0$, it vanishes. Equation (\ref{chi}) gives
$H(0,\cdot)=0$.

If the assertion about $H$ fails, there exist points $x_j$ with
distinct positive radii $r_j=|x_j|$ tending to zero such that
$H(x_j,\cdot)=0$. Rotating $x_j$ to $r_j e_1$ gives
$H(r_j e_1,\cdot)=0$. For each fixed $y\ne0$ the components of
$H(te_1,y)$ are real analytic in $t$ along the diameter. Since
they vanish at all $r_j$, they vanish on the diameter. This holds
for every $y\ne0$, so rotations give $H=0$ throughout the ball.
By (\ref{LS}), $\Ric_{ij}=\Lambda(|x|^2)g_{ij}$, contradicting
Theorem~\ref{SchurAll}. The assertion about $\chi$ follows from
Theorem~\ref{A}.

Fix $0<|x|<\epsilon$. Since $\chi$ annihilates the radial vector,
its restriction to the indicatrix is nonzero somewhere. Hence
$U=\mathcal{P}_x(\chi|_{T\Sigma})$ is nonzero at some $w$.
On $T_w\Sigma$ the eigenvalues of $U_w$ are $a$ and $-a$ for
some $a>0$. Choose $g_w$-orthonormal eigenvectors $e_1,e_2$
in that order. For $v=e_1\cos t+e_2\sin t$, (\ref{caseRic}) gives
\[
 {\cal K}(w,v)=g_w(R_wv,v)
 ={\Lambda(|x|^2)\over2}-3a(\cos^2 t-\sin^2 t).
\]
Thus the extreme values satisfy
\[
 \min_{v\in T_w\Sigma\setminus\{0\}}{\cal K}(w,v)
 ={\Lambda(|x|^2)\over2}-3a,\qquad
 \max_{v\in T_w\Sigma\setminus\{0\}}{\cal K}(w,v)
 ={\Lambda(|x|^2)\over2}+3a.
\]
\qedend

For instance, take $\Lambda(t)=t$ as in \cite{HVF}.
At the center (\ref{caseRic}) gives $R_y=0$ for every $y\ne0$.
At each nearby nonzero point some pole has two different flag
curvatures with mean $|x|^2/2$. For a radial pole, however, the
rotations about the radial axis preserve the pole and act
transitively on the unit circle in its perpendicular plane.
All flags with that pole have curvature $|x|^2/2$.

For a general regular three-dimensional metric with
$\Ric=2cF^2$ and $c$ constant, (\ref{caseRic}) reduces the
question of constant flag curvature to whether $\chi$ must vanish.
The variable-coefficient examples do not decide this question.

\subsection{Insufficiency of data on an open cone}
\begin{prop}\label{cone}
There exists a smooth Finsler metric $F$ on a neighborhood of
$0\in\R^3$ with $F(0,y)=|y|$ for all $y$ and a nonempty open
cone $\mathcal{C}\subset\R^3\setminus\{0\}$ such that
\[
 \Ric_{ij}(0,y)=0,\qquad R_y\ne0\qquad (y\in\mathcal{C}).
\]
\end{prop}
\proofstart
Take stereographic coordinates $(u,v)$ on a disk of the round
unit sphere. Its metric is $h=e^{2f}(du^2+dv^2)$. On this disk
put $A=du^2-dv^2$. This tensor is trace-free and divergence-free.
Indeed, for a trace-free symmetric two-tensor in these coordinates,
\[
 \nabla^a A_{ab}=e^{-2f}(\partial_u A_{ub}+\partial_v A_{vb}),
\]
since the connection terms from
$\Gamma^c_{ab}=\delta^c_a f_b+\delta^c_b f_a-\delta_{ab}f_c$
cancel. Multiply $A$ by a smooth cutoff supported in the disk
and equal to one on a smaller disk $D$, and extend by zero.
Raise one index with $h$, set the radial component to zero,
and extend by degree two to obtain $U_{rw}=r^2 U_w$.
In the Euclidean cone metric $dr^2+r^2h$, the angular components
of its divergence are $r^2\nabla^a A_{ab}$ and the radial component
is $-r\,\tr_h A$. Thus on $\mathcal{C}=\{rw:r>0,\ w\in D\}$,
\[
 U\ne0,\qquad \tr U=0,\qquad U^m{}_{i\cdot m}=0.
\]

Lower indices with the Euclidean metric and define
\[
 L(x,y)={1\over2}|y|^2-{1\over6}U_{ij}(y)x^ix^j,
 \qquad F=\sqrt{2L}.
\]
Since $U$ is smooth and homogeneous of degree two, its second
vertical derivatives are bounded on the unit sphere and have
degree zero. Thus for a constant $C$ independent of $y\ne0$,
\[
 L_{\cdot a\cdot b}z^az^b
 =|z|^2-{1\over6}x^ix^j U_{ij\cdot a\cdot b}z^az^b
 \geq(1-C|x|^2)|z|^2 .
\]
For small $|x|$ the Hessian is positive definite and
$2L=L_{\cdot a\cdot b}y^ay^b>0$. Hence $F$ is a Finsler metric. To check its curvature put
$M_{ik}=L_{x^i x^k}(0,y)=-U_{ik}/3$. At the origin $G^i=0$
identically in $y$. Differentiating the spray formula gives
\[
 2G^i_{x^k}=y^a M_{ak\cdot i}-M_{ik}=-2M_{ik},
\]
where $y^aM_{ak}=0$ was differentiated in $y^i$.
The terms quadratic in the spray and its vertical derivatives
vanish at the origin. Hence
\[
 R^i{}_k=2G^i_{x^k}-y^jG^i_{x^j\cdot k}
        =-2M_{ik}+y^jM_{ij\cdot k}=-3M_{ik}=U_{ik}.
\]
Thus $\Ric=0$ in every direction at $0$. On the cone over $D$,
(\ref{chi}) gives $\chi=0$ and hence $H=0$ there. By (\ref{LS})
the Ricci tensor and its mean agree with those of the Euclidean
metric throughout this cone, although $R_y\ne0$. Even all vertical
derivatives of these data at an interior direction cannot give
a universal pointwise formula of the form (\ref{classical}).
\qedend

\end{document}